\documentclass[11pt]{amsart}
\usepackage[margin=1.1in]{geometry}
\usepackage{amsmath,amssymb,amsthm}
\usepackage{enumitem}
\usepackage[dvipsnames]{xcolor}
\usepackage[colorlinks=true,linkcolor=red,citecolor=red,pagebackref=true]{hyperref}

\newtheorem{theorem}{Theorem}[section]
\newtheorem{lemma}[theorem]{Lemma}
\newtheorem{proposition}[theorem]{Proposition}
\newtheorem{corollary}[theorem]{Corollary}
\theoremstyle{definition}
\newtheorem{definition}[theorem]{Definition}
\newtheorem{remark}[theorem]{Remark}
\newtheorem{example}[theorem]{Example}

\newcommand{\kk}{\Bbbk}
\newcommand{\Ind}{\operatorname{Ind}}
\newcommand{\lk}{\operatorname{lk}}
\newcommand{\del}{\operatorname{del}}
\newcommand{\supp}{\operatorname{supp}}
\newcommand{\ord}{\operatorname{ord}}
\newcommand{\F}{\mathcal F}
\newcommand{\NN}{\mathbb N}
\newcommand{\ba}{\mathbf a}
\newcommand{\bb}{\mathbf b}
\newcommand{\Hred}{\widetilde H}
\newcommand{\gj}{\vee}   

\title[SCM property of powers and symbolic powers of edge ideals]{The sequentially Cohen--Macaulay property for powers and symbolic powers of edge ideals}
\author{Nguyen Cong Minh}
\address{School of Applied Mathematics and Informatics, Hanoi University of Science and Technology, 1 Dai Co Viet, Hanoi, Vietnam}
\email{minh.nguyencong@hust.edu.vn}
\author{Thanh Vu}
\address{Institute of Mathematics, VAST, 18 Hoang Quoc Viet, Hanoi, Vietnam}
\email{vuqthanh@gmail.com}

\makeatletter
\@namedef{subjclassname@2020}{%
	\textup{2020} Mathematics Subject Classification}
\makeatother

\begin{document}

\begin{abstract}
Let $G$ be a finite simple graph and let $I(G)\subseteq S=\kk[x_v\mid v\in V(G)]$ be its edge ideal
over a field $\kk$, where $I(G)^{(t)}$ denotes the $t$-th symbolic power of $I(G)$. We prove that
$S/I(G)^{(t)}$ is sequentially Cohen--Macaulay for a fixed integer $t\ge3$ (equivalently, for all
$t\ge1$) if and only if $G$ is $(P_4,C_4,P_3\sqcup P_3)$-free. Furthermore, we prove that
$S/I(G)^t$ is sequentially Cohen--Macaulay for a fixed integer $t\ge3$ (equivalently, for all $t\ge1$) if and only if $G$ is $(P_4,C_4,P_3\sqcup P_3,P_3\sqcup K_3)$-free.
\end{abstract}

\maketitle

\section{Introduction}

Let $S=\kk[x_1,\dots,x_n]$ be a standard graded polynomial ring over a field $\kk$. The
Cohen--Macaulayness of ordinary and symbolic powers of radical ideals has been extensively studied.
Cowsik and Nori \cite{CN} proved that, for a homogeneous radical ideal $I\subseteq S$, the quotient
$S/I^t$ is Cohen--Macaulay for infinitely many integers $t\ge1$ if and only if $I$ is a complete
intersection. For Stanley--Reisner ideals, Minh and Trung \cite{MT} and Varbaro \cite{Va}
independently established that $S/I_\Delta^{(t)}$ is Cohen--Macaulay for every $t\ge1$ if and only if
$\Delta$ is a matroid. In the setting of edge ideals, Rinaldo, Terai, and Yoshida \cite{RTY} proved
that $S/I(G)^{(t)}$ is Cohen--Macaulay for some $t\ge3$ if and only if $G$ is a disjoint union of
complete graphs. This result was subsequently extended by Terai and Trung \cite{TT}, who showed that,
for an arbitrary simplicial complex $\Delta$, the Cohen--Macaulayness of $S/I_\Delta^{(t)}$ for a single
integer $t\ge3$ already forces $\Delta$ to be a matroid.

The sequentially Cohen--Macaulay property, introduced by Stanley \cite{St} as an algebraic
counterpart of nonpure shellability \cite{BW1,BW2}, is a natural generalization of the
Cohen--Macaulay property. It provides a broader framework for studying the homological properties of
Stanley--Reisner rings and their powers. For edge ideals, sequential Cohen--Macaulayness has been
studied extensively; see, for example, \cite{FV,VT,Wo}. More recently, Diem, Minh, and Vu \cite{DMV}
classified graphs whose edge-weighted edge ideals are sequentially Cohen--Macaulay, using the
associated radical criterion established by Jafari and Sabzrou \cite{JS}.

Motivated by these developments, we investigate the sequential Cohen--Macaulayness of ordinary and
symbolic powers of edge ideals. In particular, we establish analogues of the classification results
of Rinaldo--Terai--Yoshida \cite{RTY} and Terai--Trung \cite{TT} in the sequentially
Cohen--Macaulay setting. Our results provide forbidden induced subgraph characterizations of graphs
whose ordinary or symbolic powers of edge ideals are sequentially Cohen--Macaulay.

For a family of graphs $\mathcal H$, we say that a graph $G$ is $\mathcal H$-free if $G$ contains no
induced subgraph isomorphic to any member of $\mathcal H$. Our main results are the following two
theorems. They hold over every field $\kk$.

\begin{theorem}\label{thm:sym}
Let $G$ be a finite simple graph, and let $I(G)$ denote its edge ideal in $S$. The
following conditions are equivalent:
\begin{enumerate}[label=(\arabic*)]
\item $S/I(G)^{(t)}$ is sequentially Cohen--Macaulay for every integer $t\ge1$;
\item $S/I(G)^{(t)}$ is sequentially Cohen--Macaulay for some integer $t\ge3$;
\item $G$ is $(P_4,C_4,P_3\sqcup P_3)$-free.
\end{enumerate}
\end{theorem}

\begin{theorem}\label{thm:pow}
Let $G$ be a finite simple graph, and let $I(G)$ denote its edge ideal in $S$. The
following conditions are equivalent:
\begin{enumerate}[label=(\arabic*)]
\item $S/I(G)^t$ is sequentially Cohen--Macaulay for every integer $t\ge1$;
\item $S/I(G)^t$ is sequentially Cohen--Macaulay for some integer $t\ge3$;
\item $G$ is $(P_4,C_4,P_3\sqcup P_3,P_3\sqcup K_3)$-free.
\end{enumerate}
\end{theorem}

\begin{remark}\label{rem:sharp}
The lower bound $t\ge3$ in Theorems~\ref{thm:sym} and~\ref{thm:pow} is best possible. Indeed,
$S/I(C_5)^2=S/I(C_5)^{(2)}$ is Cohen--Macaulay (and hence sequentially Cohen--Macaulay), because $C_5$ has no triangle, so that $I(C_5)^{(2)}=I(C_5)^2$, and $\Ind(C_5)$ is a $5$-cycle, which has diameter $2$; see \cite{MT}. Neither $S/I(C_5)^t$ nor $S/I(C_5)^{(t)}$ is sequentially
Cohen--Macaulay for any $t\ge3$, since $C_5$ contains an induced $P_4$. A bipartite example is
the path $P_5$: it contains an induced $P_4$, but $S/I(P_5)^2=S/I(P_5)^{(2)}$ is sequentially
Cohen--Macaulay (Example~\ref{ex:P5}).
\end{remark}

The proofs of our main results combine the associated radical criterion of Jafari and Sabzrou
\cite{JS} with a simplicial obstruction lemma (Lemma~\ref{lem:obs}). This combination allows us to
show that, for a fixed integer $t\ge3$, the sequential Cohen--Macaulayness of either $S/I(G)^t$ or
$S/I(G)^{(t)}$ forces $G$ to be $P_4$-free. We then invoke a structural characterization of
$P_4$-free graphs due to Seinsche \cite{Se} and Corneil, Lerchs, and Stewart-Burlingham \cite{CLS}.
This characterization enables us to construct the graphs satisfying the forbidden induced subgraph
conditions recursively using joins and disjoint unions with complete graphs. We further show that the
sequential Cohen--Macaulayness of ordinary and symbolic powers is preserved under these graph
operations, which allows us to complete the characterizations.

The paper is organized as follows. In Section~\ref{sec:graphs}, we recall basic graph-theoretic notions
and develop recursive constructions of $(P_4,C_4,P_3\sqcup P_3)$-free graphs and
$(P_4,C_4,P_3\sqcup P_3,P_3\sqcup K_3)$-free graphs. In Section~\ref{sec:scm}, we recall the notion of
sequentially Cohen--Macaulay simplicial complexes and establish the simplicial obstruction lemma. In
Section~\ref{sec:obs}, we analyze the associated radicals of ordinary and symbolic powers and derive
the corresponding graph-theoretic obstructions. Finally, in Section~\ref{sec:pres}, we prove our main
theorems.

\section{A constructive characterization of a class of \texorpdfstring{$P_4$}{P4}-free graphs}\label{sec:graphs}

Throughout, $G=(V(G),E(G))$ denotes a finite simple graph. For a vertex $z\in V(G)$, let
\[
N_G(z)=\{w\in V(G)\mid\{z,w\}\in E(G)\}
\]
denote its open neighborhood, and let $N_G[z]=N_G(z)\cup\{z\}$ denote its closed neighborhood. A
vertex $z\in V(G)$ is called universal if $N_G[z]=V(G)$ (equivalently, $G\cong(G-z)\gj K_1$). For a
subset $W\subseteq V(G)$, we set
\[
N_G(W)=\bigcup_{z\in W}N_G(z)\quad\text{and}\quad N_G[W]=\bigcup_{z\in W}N_G[z].
\]
We write $G[W]$ for the subgraph of $G$ induced by $W$, and, for a vertex $z\in V(G)$, we set
\[
G_z=G[V(G)\setminus N_G[z]].
\]

\begin{definition}
Let $G$ be a simple graph. A subset $U\subseteq V(G)$ is an independent set of $G$ if no two vertices
in $U$ are adjacent in $G$. An independent set $U$ is maximal if it is not properly contained in any
other independent set of $G$. The independence number of $G$, denoted by $\alpha(G)$, is the
cardinality of a maximum independent set of $G$.
\end{definition}

\begin{definition}
For vertex-disjoint graphs $G_1$ and $G_2$, we denote their disjoint union by $G_1\sqcup G_2$ and
their join by $G_1\gj G_2$. Recall that $G_1\gj G_2$ is obtained from $G_1\sqcup G_2$ by adding
all edges between vertices of $G_1$ and vertices of $G_2$. Note that $\Ind(G_1\gj G_2)=\Ind(G_1)\sqcup\Ind(G_2)$
and $\Ind(G_1\sqcup G_2)=\Ind(G_1)*\Ind(G_2)$.
\end{definition}

We denote by $K_n$, $P_n$, and $C_n$ the complete graph, path, and cycle on $n$ vertices,
respectively. We recall the following classical characterization of $P_4$-free graphs, due to
Seinsche \cite{Se} and Corneil, Lerchs, and Stewart-Burlingham \cite[Theorem 2]{CLS}.

\begin{theorem}\label{thm:cograph}
A graph $G$ is $P_4$-free if and only if every connected induced subgraph of $G$ with at least two
vertices can be expressed as a join $G_1\gj G_2$ of two nonempty induced subgraphs.
\end{theorem}

The following proposition gives a constructive characterization of the class of graphs appearing in
our characterization of the sequential Cohen--Macaulayness of ordinary and symbolic powers of edge
ideals.

\begin{proposition}\label{prop:classT}
Let $G$ be a finite simple graph. Then $G$ is $(P_4,C_4,P_3\sqcup P_3)$-free if and only if it can be
obtained from the graph with no vertices by repeatedly applying the following two operations:
\begin{enumerate}[label=(\arabic*)]
\item $H\longmapsto H\gj K_1$;
\item $H\longmapsto H\sqcup K_n$, for some integer $n\ge1$.
\end{enumerate}
\end{proposition}

\begin{proof} Both operations preserve $(P_4,C_4,P_3\sqcup P_3)$-freeness. For (1), none of $P_4$, $C_4$,
$P_3\sqcup P_3$ has a vertex adjacent to all its other vertices, so an induced copy in $H\gj K_1$
avoids the new vertex. For (2), $P_4$ and $C_4$ are connected and not complete, so an induced copy
lies in $H$; and an induced $P_3\sqcup P_3$ cannot use $K_n$, which has no induced $P_3$.
Conversely, we argue by induction on $|V(G)|$. The assertion is immediate when $|V(G)|\le1$. Suppose
that $|V(G)|\ge2$ and that $G$ is $(P_4,C_4,P_3\sqcup P_3)$-free.
\begin{enumerate}[label=(\arabic*)]
\item If $G$ is connected, then Theorem~\ref{thm:cograph} implies that $G\cong G_1\gj G_2$ for some
nonempty induced subgraphs $G_1$ and $G_2$. Since $G$ is $C_4$-free, at least one of $G_1$ and $G_2$
must be a clique; otherwise, choosing two nonadjacent vertices from each would give an induced $C_4$.
Consequently, $G$ has a universal vertex $x$, and hence $G\cong(G-x)\gj K_1$. By the induction
hypothesis, $G-x$ can be obtained from the empty graph by repeatedly applying the two prescribed
operations. The same is therefore true of $G$.
\item If $G$ is disconnected, write $G=G_1\sqcup G_2\sqcup\cdots\sqcup G_m$ as a disjoint union of its
connected components, where $m\ge2$. Since $G$ is $(P_3\sqcup P_3)$-free, at least one of its connected
components must be a clique (a connected graph that is not complete contains an induced $P_3$).
Without loss of generality, suppose that $G_m$ is a clique. By the induction hypothesis,
$G_1\sqcup\cdots\sqcup G_{m-1}$ can be obtained from the empty graph by repeatedly applying the two
prescribed operations. Adding the component $G_m\cong K_n$, for some $n\ge1$, completes the
construction.
\end{enumerate}
This completes the induction and the proof.
\end{proof}

\begin{remark}\label{rem:univ}
As in the above proof, every connected $(P_4,C_4)$-free graph with at least two vertices has a universal vertex. We use this repeatedly.
\end{remark}

\begin{proposition}\label{prop:classU}
Let $G$ be a finite simple graph. Then $G$ is $(P_4,C_4,P_3\sqcup P_3,P_3\sqcup K_3)$-free if and only
if it can be obtained from a disjoint union of complete graphs
\[
K_{n_1}\sqcup\cdots\sqcup K_{n_r},\qquad r\ge0,\ n_i\ge1,
\]
by repeatedly applying the following operations:
\begin{enumerate}[label=(\arabic*)]
\item $H\longmapsto H\gj K_1$;
\item $H\longmapsto H\sqcup K_1$;
\item $H\longmapsto H\sqcup K_2$.
\end{enumerate}
\end{proposition}

\begin{proof}
It is clear that a disjoint union of complete graphs is $(P_4,C_4,P_3\sqcup P_3,P_3\sqcup K_3)$-free (its induced subgraphs are again disjoint unions of complete graphs), and each of the three
operations preserves this property (as in the proof of Proposition~\ref{prop:classT}: none of the four graphs has a vertex adjacent to all its other vertices, and every component of each of them has at least three vertices, so it cannot meet a new component $K_1$ or $K_2$). Conversely, we argue by
induction on $|V(G)|$. The assertion is immediate when $|V(G)|\le1$. Suppose that $|V(G)|\ge2$ and that
$G$ is $(P_4,C_4,P_3\sqcup P_3,P_3\sqcup K_3)$-free.
\begin{enumerate}[label=(\arabic*)]
\item If $G$ is connected, then the argument in the proof of Proposition~\ref{prop:classT} shows that
$G$ has a universal vertex $x$. Thus $G\cong(G-x)\gj K_1$, and the induction hypothesis applies to
$G-x$.
\item If $G$ is disconnected, write $G=G_1\sqcup G_2\sqcup\cdots\sqcup G_m$ as a disjoint union of its
connected components, where $m\ge2$. If some component is isomorphic to $K_1$ or $K_2$, we remove
that component and apply the induction hypothesis to the remaining graph. We can then recover $G$ by
applying the corresponding operation (2) or (3).

It remains to consider the case in which every connected component has at least three vertices. We
claim that every component must be a clique. Otherwise, suppose that $G_i$ is a non-complete
component. Since $G_i$ is connected, it contains an induced $P_3$. Choose another component $G_j$,
where $j\ne i$. If $G_j$ is a clique, then, since it has at least three vertices, it contains an
induced $K_3$, giving an induced $P_3\sqcup K_3$ in $G$. On the other hand, if $G_j$ is not a clique,
then its connectedness guarantees an induced $P_3$, giving an induced $P_3\sqcup P_3$ in $G$. Both
possibilities contradict our hypothesis on $G$. Therefore, every connected component is a clique, and
$G$ is a disjoint union of complete graphs, as desired.
\end{enumerate}
This completes the induction and the proof.
\end{proof}

\section{Sequential Cohen--Macaulay modules and a simplicial obstruction}\label{sec:scm}

\subsection{Sequential Cohen--Macaulay modules}
Let $S=\kk[x_1,\dots,x_n]$ be a standard graded polynomial ring over a field $\kk$, and let
$\mathfrak m=(x_1,\dots,x_n)$ be the maximal homogeneous ideal of $S$. We first recall some notation
and preliminary results.

For a finitely generated graded $S$-module $L$, the depth of $L$ is defined by
$\operatorname{depth}(L)=\min\{i\mid H^i_{\mathfrak m}(L)\ne0\}$, where $H^i_{\mathfrak m}(L)$ denotes the
$i$-th local cohomology module of $L$ with respect to $\mathfrak m$.

\begin{definition}
A finitely generated graded $S$-module $L$ is called Cohen--Macaulay if $\operatorname{depth}L=\dim L$. A
homogeneous ideal $I\subseteq S$ is said to be Cohen--Macaulay if $S/I$ is a Cohen--Macaulay
$S$-module.
\end{definition}

\begin{definition}
Let $M$ be a finitely generated graded module over $S$. We say that $M$ is sequentially
Cohen--Macaulay if there exists a filtration
\[
0=M_0\subset M_1\subset\cdots\subset M_r=M
\]
of $M$ by graded $S$-modules such that $\dim(M_i/M_{i-1})<\dim(M_{i+1}/M_i)$ for all $1\le i\le r-1$,
where $\dim$ denotes Krull dimension, and $M_i/M_{i-1}$ is Cohen--Macaulay for all $1\le i\le r$.
\end{definition}

By \cite[Theorem 2.11]{STY}, we have the following result.

\begin{lemma}\label{lem:tensor}
Let $I\subseteq R$ and $J\subseteq S$ be homogeneous ideals in standard graded polynomial rings $R$
and $S$ over $\kk$, and let $T=R\otimes_\kk S$. Then $T/(IT+JT)$ is sequentially Cohen--Macaulay
if and only if both $R/I$ and $S/J$ are sequentially Cohen--Macaulay.
\end{lemma}

\subsection{Simplicial complexes}
Let $\Delta$ be a simplicial complex on a finite vertex set $V$. We denote by $\F(\Delta)$ the set of
facets (maximal faces) of $\Delta$ and write $\langle F_1,\dots,F_m\rangle$ for the simplicial complex
generated by the faces $F_1,\dots,F_m$. The dimension of a face $\sigma\in\Delta$ is
$\dim(\sigma)=|\sigma|-1$, and $\dim\Delta=\max\{\dim\sigma\mid\sigma\in\Delta\}$. For $\sigma\in\Delta$, the
link and deletion of $\sigma$ in $\Delta$ are given by
\[
\lk_\Delta(\sigma)=\{\tau\in\Delta\mid\tau\cap\sigma=\emptyset,\ \tau\cup\sigma\in\Delta\}
\quad\text{and}\quad
\del_\Delta(\sigma)=\{\tau\in\Delta\mid\tau\cap\sigma=\emptyset\}.
\]
For $0\le d\le\dim\Delta$, the pure $d$-skeleton of $\Delta$ is
$\Delta^{[d]}=\langle\tau\in\Delta\mid\dim\tau=d\rangle$. The $d$-skeleton is
$\Delta^{(d)}=\{\tau\in\Delta\mid\dim\tau\le d\}$. We adopt the convention that the void complex
$\emptyset$ has no faces, whereas the irrelevant complex $\{\emptyset\}$ has $\emptyset$ as its unique
face.

Let $\Delta_1$ and $\Delta_2$ be simplicial complexes. The join of $\Delta_1$ and $\Delta_2$, denoted by
$\Delta_1*\Delta_2$, is the simplicial complex on the vertex set $V(\Delta_1)\sqcup V(\Delta_2)$ whose facets are
precisely the sets $F\cup G$, where $F$ is a facet of $\Delta_1$ and $G$ is a facet of $\Delta_2$.

\begin{definition}
Let $\Delta$ be a simplicial complex.
\begin{enumerate}[label=(\arabic*)]
\item The $q$-th reduced homology group of $\Delta$ with coefficients in $\kk$, denoted by
$\Hred_q(\Delta;\kk)$, is the $q$-th homology group of the augmented oriented chain complex of $\Delta$ over
$\kk$.
\item A simplicial complex $\Delta$ is called acyclic (over $\kk$) if $\Hred_i(\Delta;\kk)=0$ for all $i$.
\end{enumerate}
\end{definition}

For each subset $F$ of $[n]$, let $x_F=\prod_{i\in F}x_i$ be a squarefree monomial of $S$. We now
recall the Stanley--Reisner correspondence.

\begin{definition}
\begin{enumerate}[label=(\arabic*)]
\item For a squarefree monomial ideal $I\subseteq S$, the Stanley--Reisner complex of $I$ is defined by
$\Delta(I)=\{F\subseteq[n]\mid x_F\notin I\}$.
\item For a simplicial complex $\Delta$ on the vertex set $[n]$, the Stanley--Reisner ideal of $\Delta$ is
defined by $I_\Delta=(x_F\mid F\notin\Delta)$.
\end{enumerate}
\end{definition}

From the definition, we have the following lemma.

\begin{lemma}\label{lem:SR}
Let $I,J\subseteq S$ be squarefree monomial ideals of $S=\kk[x_1,\dots,x_n]$. Then:
\begin{enumerate}[label=(\arabic*)]
\item $I\subseteq J$ if and only if $\Delta(I)\supseteq\Delta(J)$;
\item $\Delta(I+J)=\Delta(I)\cap\Delta(J)$;
\item $\Delta(I\cap J)=\Delta(I)\cup\Delta(J)$.
\end{enumerate}
\end{lemma}

A simplicial complex $\Delta$ is (sequentially) Cohen--Macaulay if the Stanley--Reisner ring $S/I_\Delta$
is. We collect standard criteria for (sequentially) Cohen--Macaulay simplicial complexes below.

\begin{theorem}\label{thm:criteria}
Let $\Delta$ be a simplicial complex and $\kk$ a field.
\begin{enumerate}[label=(\arabic*)]
\item Reisner's criterion \cite{Re}: $\Delta$ is Cohen--Macaulay over $\kk$ if and only if
$\Hred_i(\lk_\Delta(\sigma);\kk)=0$ for all $\sigma\in\Delta$ and all $i<\dim\lk_\Delta(\sigma)$ (with the
convention $\dim\emptyset=-1$).
\item Duval \cite[Theorem 3.3]{Du}: $\Delta$ is sequentially Cohen--Macaulay over $\kk$ if and only if
$\Delta^{[d]}$ is Cohen--Macaulay over $\kk$ for every $0\le d\le\dim\Delta$.
\item Links \cite{BW1,Wo}: if $\Delta$ is sequentially Cohen--Macaulay over $\kk$, then $\lk_\Delta(\sigma)$
is sequentially Cohen--Macaulay over $\kk$ for every $\sigma\in\Delta$.
\item Joins: a join $\Delta_1*\Delta_2$ of non-void complexes is sequentially Cohen--Macaulay over $\kk$
if and only if both $\Delta_1$ and $\Delta_2$ are; this is Lemma~\ref{lem:tensor}. In particular, a cone
$\{v\}*\Delta$ is sequentially Cohen--Macaulay if and only if $\Delta$ is.
\item Vertex decomposable complexes (Definition~\ref{def:VD}) are shellable in the nonpure sense
\cite[Theorem 11.3]{BW2}, and nonpure shellable complexes are sequentially Cohen--Macaulay over every
field \cite[Chapter III, Proposition 2.10]{St}.
\end{enumerate}
\end{theorem}

\begin{definition}\label{def:VD}
A simplicial complex $\Delta$ is vertex decomposable if either $\Delta$ is a simplex or $\Delta=\{\emptyset\}$ or there exists a shedding vertex $v\in V(\Delta)$ such that both $\del_\Delta(v)$ and $\lk_\Delta(v)$ are vertex
decomposable and every facet of $\del_\Delta(v)$ is a facet of $\Delta$ (equivalently, no face of
$\lk_\Delta(v)$ is a facet of $\del_\Delta(v)$. By convention, vertex decomposable complexes are
non-void.)
\end{definition}

From Theorem \ref{thm:criteria}, we also obtain the following three elementary facts.

\begin{lemma}\label{lem:point}
Let $\Gamma$ be a simplicial complex with at least one vertex, and let $p$ be a new vertex. Then
$\Gamma\sqcup\{p\}$ is sequentially Cohen--Macaulay if and only if $\Gamma$ is.
\end{lemma}

\begin{lemma}\label{lem:skeleton}
If $\Gamma$ is Cohen--Macaulay of dimension $d$ and $0\le r\le d$, then $\Gamma^{(r)}=\Gamma^{[r]}$ is
Cohen--Macaulay of dimension $r$.
\end{lemma}

\begin{lemma}[Gluing]\label{lem:gluing}
Let $A,B$ be Cohen--Macaulay complexes of dimension $d$ such that $A\cap B$ is Cohen--Macaulay of
dimension $d-1$. Then $A\cup B$ is Cohen--Macaulay of dimension $d$.
\end{lemma}

The following lemma gives the main simplicial obstruction for the sequential Cohen--Macaulay property
and plays an important role in our characterization. We fix the following notation: let $G$ be a
finite simple graph, and denote by $\Ind(G)$ the simplicial complex of independent sets of $G$. For an
independent set $A$ of $G$, we denote by $\Delta_A$ the subcomplex of $\Ind(G)$ generated by the facets
of $\Ind(G)$ containing $A$.

\begin{lemma}\label{lem:obs}
Let $G$ be a finite simple graph, and let $A,B\subseteq V(G)$ be independent sets of $G$ with $|A|\ge2$
and $|B|\ge2$ such that every vertex of $A$ has a neighbor in $B$ and every vertex of $B$ has a
neighbor in $A$. Then the subcomplex $\Delta=\Delta_A\cup\Delta_B\subseteq\Ind(G)$ is not sequentially
Cohen--Macaulay over any field $\kk$.
\end{lemma}

\begin{proof}
Let $\sigma$ be a facet of $\Delta_A\cap\Delta_B$ (possibly $\emptyset$), and fix facets $M_A\in\Delta_A$ and
$M_B\in\Delta_B$ of $\Ind(G)$ such that $\sigma\cup A\subseteq M_A$ and $\sigma\cup B\subseteq M_B$.

We claim that $\sigma\cap A=\emptyset$ and $\sigma\cap B=\emptyset$. Assume by contradiction that there exists a
vertex $a\in\sigma\cap A\subseteq M_B$. Since $a\in A$, by assumption it has a neighbor $b\in B\subseteq M_B$,
which is a contradiction because $M_B$ is an independent set. By symmetry, $\sigma\cap B=\emptyset$.

Set $d=|\sigma|+1$, and pick distinct vertices $a_1,a_2\in A$ and $b_1,b_2\in B$. The faces
$\sigma\cup\{a_1,a_2\}$ and $\sigma\cup\{b_1,b_2\}$ belong to $\Delta$ and have dimension $d$. Hence, the link
$\Gamma=\lk_{\Delta^{[d]}}(\sigma)$ is pure of dimension $1$ and contains the facets $\{a_1,a_2\}$ and
$\{b_1,b_2\}$. Every vertex $v$ of $\Gamma$ satisfies $\sigma\cup\{v\}\in\Delta$. Define two subsets
\[
V_A=\{v\in V(\Gamma)\mid\sigma\cup\{v\}\in\Delta_A\}\quad\text{and}\quad V_B=\{v\in V(\Gamma)\mid\sigma\cup\{v\}\in\Delta_B\}.
\]
Since $\Delta=\Delta_A\cup\Delta_B$, we have $V(\Gamma)=V_A\cup V_B$. Moreover, $a_1,a_2\in V_A$ and
$b_1,b_2\in V_B$. We claim the following:
\begin{enumerate}[label=(\arabic*)]
\item $V_A\cap V_B=\emptyset$. Indeed, if $v\in V_A\cap V_B$, then $\sigma\cup\{v\}\in\Delta_A\cap\Delta_B$,
contradicting the maximality of $\sigma$.
\item There are no edges of $\Gamma$ between $V_A$ and $V_B$. Indeed, if $\{u,v\}\in\Gamma$ with $u\in V_A$
and $v\in V_B$, then $\sigma\cup\{u,v\}\in\Delta_A\cup\Delta_B$; hence either $\sigma\cup\{u,v\}\in\Delta_A$ or
$\sigma\cup\{u,v\}\in\Delta_B$. Without loss of generality, assume that $\sigma\cup\{u,v\}\in\Delta_A$. Then $v\in
V_A$, which contradicts (1) since $V_A\cap V_B=\emptyset$.
\end{enumerate}
Hence $\Gamma$ is disconnected of dimension $1$. By Theorem~\ref{thm:criteria}, $\Delta^{[d]}$ is not
Cohen--Macaulay, and therefore $\Delta$ is not sequentially Cohen--Macaulay.
\end{proof}

\section{Obstructions to the sequential Cohen--Macaulay property of powers and symbolic powers of edge ideals}\label{sec:obs}

Let $G$ be a simple graph with $V(G)=[n]$. The edge ideal of $G$ is $I(G)=(x_ux_v\mid\{u,v\}\in E(G))\subseteq S$. The
Stanley--Reisner complex of $I(G)$ is its independence complex $\Ind(G)$. Hence, the minimal primes of
$I(G)$ are
\[
\mathfrak p_M=(x_v\mid v\in V(G)\setminus M)\quad\text{for }M\in\F(\Ind(G)).
\]
The $t$-th symbolic power of $I(G)$ is $I(G)^{(t)}=\bigcap_{M\in\F(\Ind(G))}\mathfrak p_M^t$.

We will use the following characterization of sequentially Cohen--Macaulay monomial ideals by Jafari
and Sabzrou \cite[Proposition 2.23]{JS}.

\begin{lemma}\label{lem:JS}
Let $I\subseteq S$ be a monomial ideal. Then $S/I$ is sequentially Cohen--Macaulay if and only if,
for every monomial $u\notin I$, $S/\sqrt{I:u}$ is sequentially Cohen--Macaulay.
\end{lemma}

\subsection{Associated radicals}
For $\ba\in\NN^{n}$ and $U\subseteq V(G)$ we write $\ba(U)=\sum_{u\in U}a_u$, and $x^\ba=\prod_vx_v^{a_v}$.
For $s\in\mathbb Z$ put
\[
\Gamma_{\ba,s}(G)=\big\langle M\in\F(\Ind(G))\ \big|\ \ba(V(G)\setminus M)\le s\big\rangle,
\]
the subcomplex of $\Ind(G)$ generated by the facets of cost at most $s$. For an independent set
$A$, the ideal $I(G):x_A$ equals $\bigcap_{M\supseteq A}\mathfrak p_M$, since $x_A\in\mathfrak p_M$ for every
facet $M\not\supseteq A$. Hence $\Delta(I(G):x_A)=\Delta_A$, and by Lemma~\ref{lem:SR}(3),
\begin{equation}\label{eq:colon}
\Delta\Big(\bigcap_{i}(I(G):x_{A_i})\Big)=\bigcup_i\Delta_{A_i}.
\end{equation}

The degree complexes of a symbolic power of an edge ideal can be computed in another simple way and it will be used later (see \cite{MNPTV, MT,MV2}).

\begin{lemma}[Symbolic powers]\label{lem:sym}
Let $t\ge1$ and $\ba\in\NN^{n}$ with $x^\ba\notin I(G)^{(t)}$. Then
\[
\sqrt{I(G)^{(t)}:x^\ba}=\bigcap_{\ba(V(G)\setminus M)\le t-1}\mathfrak p_M,
\qquad\text{i.e.}\qquad\Delta\big(\sqrt{I(G)^{(t)}:x^\ba}\big)=\Gamma_{\ba,t-1}(G).
\]
\end{lemma}

For $\bb\in\NN^{n}$, let $\nu_\bb(G)$ be the largest size of a multiset of edges of $G$ in which every
vertex $v$ lies in at most $b_v$ edges (a \emph{$\bb$-matching}). Since $I(G)^k$ is generated by the
products of $k$ edges,
\[
\ord_{I(G)}(x^\bb)=\nu_\bb(G),
\]
where $\ord_I(f)$ denotes the largest $k$ with $f\in I^k$. For $W\subseteq V(G)$ we write
$\nu_\bb(W)=\nu_\bb(G[W])$; this equals $\ord_{I(G)}\big(\prod_{u\in W}x_u^{b_u}\big)$. The following statement is the description in \cite[Lemma 2.18]{MV1}; for the reader's convenience we include a proof.

\begin{lemma}[Ordinary powers]\label{lem:ord}
Let $t\ge1$ and $\ba\in\NN^{n}$ with $x^\ba\notin I(G)^t$. For an independent set $F$ put
\[
\kappa_\ba(F)=\ba(N_G(F))+\nu_\ba\big(V(G)\setminus N_G[F]\big).
\]
Then $\kappa_\ba$ is increasing with respect to inclusion, and
\[
\Delta^t_\ba(G):=\Delta\big(\sqrt{I(G)^t:x^\ba}\big)=\{F\in\Ind(G)\mid\kappa_\ba(F)\le t-1\}.
\]
\end{lemma}
\begin{proof}
For $F\subseteq V(G)$, $x_F\in\sqrt{I(G)^t:x^\ba}$ if and only if $\nu_{\ba+k\mathbf 1_F}(G)\ge t$ for some
$k\ge0$. If $F$ contains an edge this holds for $k=t$. Let $F$ be independent. We show
$\nu_{\ba+k\mathbf 1_F}(G)=\kappa_\ba(F)$ for $k\ge\ba(V(G))$, and $\le\kappa_\ba(F)$ for all $k$.

 It is noted that every $w\in N_G(F)$ has a neighbor in $F$; take that edge $a_w$ times, and add a maximum
$\ba$-matching of $G[V(G)\setminus N_G[F]]$. Each vertex of $F$ is used at most $\ba(N_G(F))\le k$ times.

Conversely, since $F$ is independent and no vertex of $V(G)\setminus N_G[F]$ is adjacent to $F$, every edge
either lies in $V(G)\setminus N_G[F]$ or has an endpoint in $N_G(F)$. In an
$(\ba+k\mathbf 1_F)$-matching, at most $\ba(N_G(F))$ edges have an endpoint in $N_G(F)$, and the others
form an $\ba$-matching of $G[V(G)\setminus N_G[F]]$.

Since $\nu_{\ba+k\mathbf 1_F}$ increases with $F$, so does $\kappa_\ba$.
\end{proof}

 \begin{lemma}[Bipartite support]\label{lem:bip}
Let $\ba\in\NN^{n}$ be such that $B=\supp(\ba)$ induces a bipartite subgraph of $G$. Then, for every
$t\ge1$,
\[
\sqrt{I(G)^t:x^\ba}=\sqrt{I(G)^{(t)}:x^\ba}.
\]
\end{lemma}

\begin{proof}
Both sides contain $I(G)$, so it suffices to compare the independent sets $F$ in the two
Stanley--Reisner complexes. Only edges inside $B$ can be used in an $\ba$-matching, so
$\kappa_\ba(F)=\ba(N_G(F)\cap B)+\nu_\ba(B\setminus N_G[F])$. For a bipartite graph $K$ and
$\bb\in\NN^{V(K)}$, $\nu_\bb(K)$ equals the minimum weight $\tau_\bb(K)=\min\{\bb(C)\mid C\text{ a vertex
cover of }K\}$. Indeed, replace each vertex $v$ by $b_v$ copies and each edge by all edges between the
copies. The matchings of the resulting bipartite graph are the $\bb$-matchings of $K$. A minimal vertex
cover of it contains, for each vertex $v$, either all copies of $v$ or none, so its minimum size is
$\tau_\bb(K)$. Now apply König's theorem. Hence
\[
\kappa_\ba(F)=\ba(N_G(F)\cap B)+\tau_\ba\big(G[B\setminus N_G[F]]\big).
\]
On the other hand, by Lemma~\ref{lem:sym}, $F\in\Gamma_{\ba,t-1}(G)$ if and only if some facet $M\supseteq F$
has $\ba(V(G)\setminus M)\le t-1$. For such $M$ we have $V(G)\setminus M\supseteq N_G(F)$, and
$M\cap(B\setminus N_G[F])$ is an independent set of $G[B\setminus N_G[F]]$, whose complement there is a vertex
cover. Conversely, for every independent set $J$ of $G[B\setminus N_G[F]]$, the set $F\cup J$ is independent
and lies in a facet $M$ with $M\cap(B\setminus N_G[F])\supseteq J$. Therefore
$\min_{M\supseteq F}\ba(V(G)\setminus M)=\ba(N_G(F)\cap B)+\tau_\ba(G[B\setminus N_G[F]])=\kappa_\ba(F)$. By
Lemmas~\ref{lem:sym} and~\ref{lem:ord}, the two complexes coincide; in particular $x^\ba\in I(G)^t$ if
and only if $x^\ba\in I(G)^{(t)}$.
\end{proof}

\subsection{Localization and obstructions}

\begin{lemma}\label{lem:local}
Let $G$ be a finite simple graph and let $z\in V(G)$. Let $H=G_z$ with the polynomial ring
$R=\kk[x_v\mid v\in V(H)]$ viewed as a subring of $S$. For any fixed integer $t\ge1$, we have:
\begin{enumerate}[label=(\arabic*)]
\item If $S/I(G)^{(t)}$ is sequentially Cohen--Macaulay, then $R/I(H)^{(t)}$ is sequentially
Cohen--Macaulay.
\item If $S/I(G)^t$ is sequentially Cohen--Macaulay, then $R/I(H)^t$ is sequentially Cohen--Macaulay.
\end{enumerate}
\end{lemma}

\begin{proof}
We may assume that $V(H)\ne\emptyset$ and that $H$ has at least one edge. Let $g\in R$ be a monomial with $g\notin I(H)^{(t)}$ (resp.\ $g\notin I(H)^t$) and set $f=x_z^tg$, which is a monomial of $S$. Let $\ba$ be its exponent vector and $\bb$ that of $g$; thus $a_z=t$, $a_v=0$ for $v\in N_G(z)$, and
$\ba|_{V(H)}=\bb$.

(1) A facet $M$ of $\Ind(G)$ with $z\notin M$ has cost $\ba(V(G)\setminus M)\ge a_z=t$. The facets
containing $z$ are the sets $\{z\}\cup M'$ with $M'$ a facet of $\Ind(H)$, and their cost is
$\bb(V(H)\setminus M')$. By Lemma~\ref{lem:sym}, $\Delta(\sqrt{I(G)^{(t)}:f})=\{z\}*\Gamma_{\bb,t-1}(H)$, which
is not void; that is,
\[
\sqrt{I(G)^{(t)}:f}=(x_v\mid v\in N_G(z))+\sqrt{I(H)^{(t)}:g}\,S.
\]

(2) Let $F$ be an independent set of $G$. If $F\cap N_G(z)\ne\emptyset$, then $z\in N_G(F)$ and
$\kappa_\ba(F)\ge t$. Otherwise $F=F'$ or $F=F'\cup\{z\}$ with $F'$ an independent set of $H$. Every edge at $z$
or at a vertex of $N_G(z)$ has an endpoint of weight $0$, so it cannot be used in an $\ba$-matching.
Hence $\kappa_\ba(F)=\bb(N_H(F'))+\nu_\bb(V(H)\setminus N_H[F'])$, computed in $H$. By
Lemma~\ref{lem:ord}, $\Delta(\sqrt{I(G)^t:f})=\{z\}*\Delta(\sqrt{I(H)^t:g})$, that is,
\[
\sqrt{I(G)^t:f}=(x_v\mid v\in N_G(z))+\sqrt{I(H)^t:g}\,S .
\]

In both cases $f\notin I(G)^{(t)}$ (resp.\ $f\notin I(G)^t$), and
$S/\sqrt{I(G)^{(t)}:f}\cong\big(R/\sqrt{I(H)^{(t)}:g}\big)[x_z]$ (resp.\ the same for ordinary powers). By
Lemma~\ref{lem:JS} (``only if''), the left side is sequentially Cohen--Macaulay; by
Lemma~\ref{lem:tensor}, so is $R/\sqrt{I(H)^{(t)}:g}$ (resp.\ $R/\sqrt{I(H)^t:g}$). Since this holds for
every monomial $g\notin I(H)^{(t)}$ (resp.\ $I(H)^t$), Lemma~\ref{lem:JS} (``if'') shows that
$R/I(H)^{(t)}$ (resp.\ $R/I(H)^t$) is sequentially Cohen--Macaulay.
\end{proof}

\begin{remark}\label{rem:iterate}
Applying Lemma~\ref{lem:local} successively at vertices $z_1,z_2,\dots$ of $G$, $G_{z_1}$, \dots, we may pass
from $G$ to $G\setminus N_G[U]$ for any independent set $U$. If $G$ is disconnected and $C$ is a union of
components, choosing $U$ to be a maximal independent set of $G\setminus C$ gives $G\setminus N_G[U]=C$.
\end{remark}

\begin{lemma}\label{lem:C4}
Let $G$ be a simple graph. Assume that $G$ has an induced $C_4$. Then $S/I(G)^t$ and $S/I(G)^{(t)}$ are
not sequentially Cohen--Macaulay for all $t\ge3$.
\end{lemma}

\begin{proof}
We may assume that $\{1,2,3,4\}$ forms an induced $4$-cycle of $G$ (with edges $\{1,2\}$, $\{2,3\}$,
$\{3,4\}$, and $\{4,1\}$). Let $f=x_1x_2^{t-2}x_3^{t-2}x_4$ and set
\[
J=(I(G):x_1x_3)\cap(I(G):x_2x_4).
\]
We claim that
\begin{equation}\label{eq:C4}
\sqrt{I(G)^t:f}=\sqrt{I(G)^{(t)}:f}=J.
\end{equation}

Let $\ba$ be the exponent vector of $f$ and $Q=\{1,2,3,4\}$. For a facet $M$ of $\Ind(G)$, $M\cap Q$ is
one of $\emptyset$, $\{i\}$, $\{1,3\}$, $\{2,4\}$, and the cost of $M$ is $\ba(Q)-\ba(M\cap Q)=2t-2-\ba(M\cap Q)$.
Since $t\ge3$, the singletons have weight at most $t-2$, while $\ba(\{1,3\})=\ba(\{2,4\})=t-1$. Hence the
facets of cost at most $t-1$ are exactly those containing $\{1,3\}$ or $\{2,4\}$, and
Lemma~\ref{lem:sym} together with \eqref{eq:colon} gives $\sqrt{I(G)^{(t)}:f}=J$. Since $t\ge3$, the
support of $\ba$ is $Q$, which induces the bipartite graph $C_4$; Lemma~\ref{lem:bip} gives the first
equality in \eqref{eq:C4}.

Hence \eqref{eq:C4} holds. Now, $\Delta(J)=\Delta_A\cup\Delta_B$, where $A=\{1,3\}$ and $B=\{2,4\}$.
Lemma~\ref{lem:obs} implies that $\Delta(J)$ is not sequentially Cohen--Macaulay, and Lemma~\ref{lem:JS}
then implies that $S/I(G)^t$ and $S/I(G)^{(t)}$ are not sequentially Cohen--Macaulay.
\end{proof}

\begin{lemma}\label{lem:P4}
Let $G$ be a simple graph and assume that $G$ has an induced $P_4$. Then $S/I(G)^t$ and $S/I(G)^{(t)}$
are not sequentially Cohen--Macaulay for all $t\ge4$.
\end{lemma}

\begin{proof}
We may assume that $\{1,2,3,4\}$ forms an induced $P_4$ of $G$ (with edges $\{1,2\}$, $\{2,3\}$, and
$\{3,4\}$). Let $f=x_1x_2^{t-2}x_3^{t-2}x_4$ and set $J=(I(G):x_1x_3)\cap(I(G):x_2x_4)$. We claim that
\begin{equation}\label{eq:P4}
\sqrt{I(G)^t:f}=\sqrt{I(G)^{(t)}:f}=J.
\end{equation}
As in the proof of Lemma~\ref{lem:C4}, $M\cap Q$ is now one of $\emptyset$, $\{i\}$, $\{1,3\}$, $\{1,4\}$,
$\{2,4\}$, and a facet has cost at most $t-1$ if and only if $\ba(M\cap Q)\ge t-1$. Here
$\ba(\{1,4\})=2<t-1$ because $t\ge4$; this is where the hypothesis $t\ge4$ is used. So again exactly the
facets containing $\{1,3\}$ or $\{2,4\}$ are selected, and $\sqrt{I(G)^{(t)}:f}=J$. The support $Q$ induces
the bipartite graph $P_4$, and Lemma~\ref{lem:bip} gives the first equality. Hence \eqref{eq:P4} holds. Now, $\Delta(J)=\Delta_A\cup\Delta_B$, where $A=\{1,3\}$ and $B=\{2,4\}$.
Lemma~\ref{lem:obs} implies that $\Delta(J)$ is not sequentially Cohen--Macaulay, and Lemma~\ref{lem:JS}
then implies that $S/I(G)^t$ and $S/I(G)^{(t)}$ are not sequentially Cohen--Macaulay.
\end{proof}

\begin{lemma}\label{lem:P4t3aux}
Let $G$ be a finite simple graph. Suppose that $S/I(G)^3$ (respectively, $S/I(G)^{(3)}$) is sequentially
Cohen--Macaulay and that $G_v=G-N_G[v]$ is $(P_4,C_4)$-free for every $v\in V(G)$. Then $G$ is
$P_4$-free.
\end{lemma}

\begin{proof}
Assume by contradiction that $G$ has an induced $P_4$. For ease of reading, we divide the proof into
several steps.

\emph{Step 1. Every induced $P_4$ extends.} Assume that $1,2,3,4$ is an induced $P_4$ of $G$ (with edges
$\{1,2\}$, $\{2,3\}$, and $\{3,4\}$). Let $\ba$ be the exponent vector of $x_2x_3^2x_4$, so
$\ba(\{1,2,3,4\})=4$. A facet $M$ has cost $4-\ba(M\cap\{1,\dots,4\})\le2$ if and only if
$\ba(M\cap\{1,\dots,4\})\ge2$, i.e.\ if and only if $3\in M$ or $\{2,4\}\subseteq M$ (the remaining
independent subsets $\{1\},\{2\},\{4\},\{1,4\}$ have weight at most $1$). By Lemmas~\ref{lem:sym}
and~\ref{lem:bip} (the support $\{2,3,4\}$ induces a path) and \eqref{eq:colon}, we deduce that
\[
\sqrt{I(G)^3:x_2x_3^2x_4}=\sqrt{I(G)^{(3)}:x_2x_3^2x_4}=(I(G):x_3)\cap(I(G):x_2x_4).
\]
By Lemma~\ref{lem:JS}, $\Delta=\Delta_{\{3\}}\cup\Delta_{\{2,4\}}$ is sequentially Cohen--Macaulay. Let $\sigma$ be a facet
of $\Delta_{\{3\}}\cap\Delta_{\{2,4\}}$. Then $\sigma\cap\{2,3,4\}=\emptyset$. We claim that $\sigma\cup\{3\}$ is a facet of
$\Ind(G)$. Indeed, if not, there exists a vertex $v$ such that $\sigma\cup\{3,v\}\in\Ind(G)$. Set $d=|\sigma|+1$
and consider $\Gamma=\lk_{\Delta^{[d]}}(\sigma)$. Then $\Gamma$ is pure of dimension $1$ and has facets $\{3,v\}$ and
$\{2,4\}$. Partitioning $V(\Gamma)$ as
\[
V_1=\{u\in V(\Gamma)\mid\sigma\cup\{u\}\in\Delta_{\{3\}}\}\quad\text{and}\quad V_2=\{u\in V(\Gamma)\mid\sigma\cup\{u\}\in\Delta_{\{2,4\}}\}
\]
as in the proof of Lemma~\ref{lem:obs}, we deduce that $\Gamma$ is disconnected, which implies that $\Delta$
is not sequentially Cohen--Macaulay, a contradiction. Thus $\sigma\cup\{3\}$ is a facet of $\Ind(G)$. Since
$\sigma\in\Delta_{\{2,4\}}$, we have $1\notin\sigma$. Since $\{1,3\}\notin E(G)$ and $\sigma\cup\{3\}$ is a facet of $\Ind(G)$,
the vertex $1$ must have a neighbor $w\in\sigma$. Because $\sigma\cup\{3\}$ and $\sigma\cup\{2,4\}$ are independent
sets, $w$ is not adjacent to any of $2,3,4$.

\emph{Step 2. Existence of an induced $C_6$.} Let $P=1,\dots,k$ be a longest induced path in $G$, so
$k\ge4$. By Step 1, there exists a vertex $w$ adjacent to $1$ but not to any of $2,3,4$. In particular,
$w\notin\{1,2,\dots,k\}$. Since $P$ is a longest induced path, $w$ must be adjacent to some vertex $j$
with $j\ge5$; choose the smallest such $j$. Then the vertices $1,2,\dots,j,w$ induce a cycle of length
$j+1\ge6$ in $G$. Since none of $3,4,\dots,j$ is adjacent to $1$, $G_1=G-N_G[1]$ contains the
induced path $3,4,\dots,j$, and $G_1$ is $(P_4,C_4)$-free; hence $j-2\le3$, so $j=5$, and
hence $G$ has an induced $C_6$ (formed by $1,2,3,4,5,w$).

\emph{Step 3. Maximality of $\{1,4\}$ and $\{2,5\}$.} Assume that $G$ has an induced $C_6$ on
$C=\{1,2,3,4,5,6\}$ (with edges $\{1,2\}$, $\{2,3\}$, $\{3,4\}$, $\{4,5\}$, $\{5,6\}$, and $\{6,1\}$). Note
that $\{1,4\}$ is an independent set of $G$. Suppose by contradiction that $\{1,4\}$ is not a maximal
independent set of $G$; then there exists a vertex $w\in V(G)\setminus\{1,4\}$ nonadjacent to both $1$ and
$4$. Every vertex of $C\setminus\{1,4\}$ is adjacent to $1$ or $4$, so $w\notin C$. Hence
$N_G(w)\cap C\subseteq\{2,3,5,6\}$. Consider the following cases:
\begin{enumerate}[label=(\arabic*)]
\item If $N_G(w)\cap\{2,3\}=\emptyset$, then $1-2-3-4$ is an induced $P_4$ in $G_w$.
\item If $N_G(w)\cap\{5,6\}=\emptyset$, then $4-5-6-1$ is an induced $P_4$ in $G_w$.
\item If $\{2,6\}\subseteq N_G(w)$, then $w-2-1-6-w$ is an induced $C_4$ in $G_4$.
\item If $\{3,5\}\subseteq N_G(w)$, then $w-3-4-5-w$ is an induced $C_4$ in $G_1$.
\item If $N_G(w)\cap C=\{2,5\}$, then $w-5-6-1$ is an induced $P_4$ in $G_3$.
\item If $N_G(w)\cap C=\{3,6\}$, then $w-6-5-4$ is an induced $P_4$ in $G_2$.
\end{enumerate}
These cases are exhaustive: if (1) and (2) fail, $N_G(w)$ meets both $\{2,3\}$ and $\{5,6\}$; if
moreover (3) and (4) fail, then $N_G(w)\cap C$ is $\{2,5\}$ or $\{3,6\}$. Each case contradicts the
assumption that $G_v$ is $(P_4,C_4)$-free for every $v\in V(G)$ (with $v=w$ in the first two cases, and
$v=4,1,3,2$ in the remaining cases, respectively). Thus $\{1,4\}$ is a maximal independent set in $G$. By
symmetry, $\{2,5\}$ is also a maximal independent set in $G$.

Now, assume that $G$ has an induced $C_6$ on $\{1,2,3,4,5,6\}$, and let
$f=x_1x_2x_4x_5$. A facet $M$ has cost $4-|M\cap\{1,2,4,5\}|\le2$ if and only if $M$ contains one of
the independent sets $\{1,4\},\{1,5\},\{2,4\},\{2,5\}$. The support $\{1,2,4,5\}$ induces two disjoint
edges, a bipartite graph. By Lemmas~\ref{lem:sym}, \ref{lem:bip} and \eqref{eq:colon},
\[
\sqrt{I(G)^3:f}=\sqrt{I(G)^{(3)}:f}=(I(G):x_1x_4)\cap(I(G):x_1x_5)\cap(I(G):x_2x_4)\cap(I(G):x_2x_5).
\]
Set $J=\sqrt{I(G)^3:f}=\sqrt{I(G)^{(3)}:f}$ and let $\Delta=\Delta(J)$. Then
$\Delta=\Delta_{\{1,4\}}\cup\Delta_{\{1,5\}}\cup\Delta_{\{2,4\}}\cup\Delta_{\{2,5\}}$. Since $\{1,4\}$ and $\{2,5\}$ are
maximal independent sets of $G$, $\Delta_{\{1,4\}}$ and $\Delta_{\{2,5\}}$ have no faces of size at least $3$;
hence $\Delta^{[2]}=\Delta^{[2]}_{\{1,5\}}\cup\Delta^{[2]}_{\{2,4\}}$. Note that $\Delta^{[2]}_{\{1,5\}}$ and
$\Delta^{[2]}_{\{2,4\}}$ are non-empty, as they contain the faces $\{1,3,5\}$ and $\{2,4,6\}$, respectively.
Furthermore, $\Delta^{[2]}_{\{1,5\}}$ and $\Delta^{[2]}_{\{2,4\}}$ are vertex-disjoint. Indeed, a vertex
$w$ of $\Delta_{\{1,5\}}$ lies in $\{1,5\}$ or is nonadjacent to $1$ and $5$; a vertex of $\Delta_{\{2,4\}}$ lies
in $\{2,4\}$ or is nonadjacent to $2$ and $4$. As $1\sim2$ and $5\sim4$, a common vertex $w$ lies outside
$\{1,2,4,5\}$ and is nonadjacent to both $1$ and $4$, contradicting the maximality of $\{1,4\}$. Thus
$\Delta^{[2]}$ is disconnected and therefore not Cohen--Macaulay. By Theorem~\ref{thm:criteria}, $\Delta$ is
not sequentially Cohen--Macaulay. By Lemma~\ref{lem:JS}, neither $S/I(G)^3$ nor $S/I(G)^{(3)}$ is
sequentially Cohen--Macaulay, a contradiction. Hence $G$ is $P_4$-free.
\end{proof}

\begin{lemma}\label{lem:P4t3}
Let $G$ be a finite simple graph. Suppose that $S/I(G)^3$ (respectively, $S/I(G)^{(3)}$) is sequentially
Cohen--Macaulay. Then $G$ is $P_4$-free.
\end{lemma}

\begin{proof}
We proceed by induction on $|V(G)|$. If $|V(G)|\le3$, the conclusion is obvious. Now assume that
$|V(G)|\ge4$.

By Lemma~\ref{lem:C4}, $G$ is $C_4$-free. For any $z\in V(G)$, by Lemma~\ref{lem:local}, $S/I(G_z)^3$
(respectively, $S/I(G_z)^{(3)}$) is sequentially Cohen--Macaulay. Hence, by the induction hypothesis,
$G_z$ is $P_4$-free, and by Lemma~\ref{lem:C4} applied to $G_z$ it is $C_4$-free. Applying
Lemma~\ref{lem:P4t3aux}, we deduce that $G$ is $P_4$-free.
\end{proof}

\begin{corollary}\label{cor:P4C4}
If $S/I(G)^t$ or $S/I(G)^{(t)}$ is sequentially Cohen--Macaulay for some $t\ge3$, then $G$ is
$(P_4,C_4)$-free.
\end{corollary}

\begin{proof}
Lemma~\ref{lem:C4} for $C_4$; Lemma~\ref{lem:P4t3} if $t=3$ and Lemma~\ref{lem:P4} if $t\ge4$ for $P_4$.
\end{proof}

\begin{lemma}\label{lem:univ}
Let $H$ be a simple graph and let $G=H\gj K_1$ (so $x$ is a
universal vertex of $G$). Assume that $S/I(G)^t$ (respectively, $S/I(G)^{(t)}$) is sequentially
Cohen--Macaulay. Then $R/I(H)^t$ (respectively, $R/I(H)^{(t)}$) is sequentially Cohen--Macaulay, where
$R$ denotes the polynomial ring on the vertices of $H$.
\end{lemma}

\begin{proof}
We may assume $V(H)\ne\emptyset$. Let $g\in R$ be a monomial with exponent vector $\bb$, and let $\ba$ be
$\bb$ extended by $a_x=0$. Note that $\Ind(G)=\Ind(H)\sqcup\{x\}$.

For symbolic powers, the facets of $\Ind(G)$ are $\{x\}$, of cost $\bb(V(H))$, and the facets $M'$ of
$\Ind(H)$, of cost $\bb(V(H)\setminus M')$. By Lemma~\ref{lem:sym}, $\Delta(\sqrt{I(G)^{(t)}:g})$ is
$\Gamma_{\bb,t-1}(H)$ or $\Gamma_{\bb,t-1}(H)\sqcup\{x\}$.

For ordinary powers, let $F$ be an independent set of $G$. If $\emptyset\ne F\subseteq V(H)$, then
$x\in N_G(F)$ has weight $0$ and $V(G)\setminus N_G[F]=V(H)\setminus N_H[F]$, so $\kappa_\ba(F)$ is computed in
$H$. Also $\kappa_\ba(\emptyset)=\nu_\ba(G)=\nu_\bb(H)$ because $a_x=0$. By Lemma~\ref{lem:ord},
$\Delta(\sqrt{I(G)^t:g})$ is $\Delta(\sqrt{I(H)^t:g})$ or $\Delta(\sqrt{I(H)^t:g})\sqcup\{x\}$; in terms of ideals,
$\sqrt{I(G)^t:g}$ is $(x)+\sqrt{I(H)^t:g}\,S$ or $x\,(x_u\mid u\in V(H))+\sqrt{I(H)^t:g}\,S$.

In both cases, if $g\notin I(H)^{(t)}$ (resp.\ $I(H)^t$), then $g\notin I(G)^{(t)}$ (resp.\ $I(G)^t$), and
the complex of $\sqrt{I(H)^{(t)}:g}$ (resp.\ $\sqrt{I(H)^t:g}$) is sequentially Cohen--Macaulay by
Lemma~\ref{lem:JS} and Lemma~\ref{lem:point} (or trivially, if it is $\{\emptyset\}$). By
Lemma~\ref{lem:JS}, $R/I(H)^{(t)}$ (resp.\ $R/I(H)^t$) is sequentially Cohen--Macaulay.
\end{proof}

\begin{lemma}\label{lem:P3P3}
Let $G$ be a simple graph. Assume that $S/I(G)^t$ (respectively, $S/I(G)^{(t)}$) is sequentially
Cohen--Macaulay for some $t\ge3$. Then $G$ is $(P_3\sqcup P_3)$-free.
\end{lemma}

\begin{proof}
By Corollary~\ref{cor:P4C4}, we deduce that $G$ is $(P_4,C_4)$-free. Hence, every connected
component of $G$ with at least two vertices has a universal vertex (Remark~\ref{rem:univ}). Fix $t\ge 3$, assume by contradiction that $G$ has an induced $P_3\sqcup P_3$, and choose such a graph $G$ with the smallest number of vertices. Such a graph $G$ cannot be connected, as otherwise it would contain a
universal vertex $x$, and $G-x$ would still contain an induced $P_3\sqcup P_3$ (which has no vertex
adjacent to all its other vertices) and would satisfy the hypothesis by Lemma~\ref{lem:univ},
contradicting the minimality of $|V(G)|$. If the two copies of $P_3$ lay in one component $C$, then
by Remark~\ref{rem:iterate} the graph $C$ would be a smaller counterexample. In other words, $G$ has at
least two connected components, each of which contains an induced $P_3$; call them $G_1$ and $G_2$.
Applying Lemma~\ref{lem:local} as in Remark~\ref{rem:iterate}, we may assume that $G=G_1\sqcup G_2$.

Let $R=\kk[x_1,\dots,x_m]$ be the polynomial ring on the vertices of $G_1$, where $x_1$ corresponds to a
universal vertex of $G_1$, and set $\mathfrak p=(x_2,\dots,x_m)$. Similarly, let $S'=\kk[y_1,\dots,y_n]$ be
the polynomial ring on the vertices of $G_2$, where $y_1$ corresponds to a universal vertex of $G_2$, and
set $\mathfrak q=(y_2,\dots,y_n)$. Write $T=\kk[x_1,\dots,x_m,y_1,\dots,y_n]$, $I_1=I(G_1)$, and
$I_2=I(G_2)$. Set $f=x_1^{t-1}y_1$. A facet $M$ of $\Ind(G)$ has cost $(t-1)[x_1\notin M]+[y_1\notin M]$,
which is at most $t-1$ if and only if $x_1\in M$ or $y_1\in M$. The support $\{x_1,y_1\}$ is independent.
By Lemmas~\ref{lem:sym}, \ref{lem:bip} and \eqref{eq:colon}, we have
\[
\sqrt{I(G)^t:f}=\sqrt{I(G)^{(t)}:f}=(I(G):x_1)\cap(I(G):y_1)=I_1+I_2+\mathfrak p\mathfrak q.
\]
Let $\Delta=\Delta(I_1+I_2+\mathfrak p\mathfrak q)=\Delta_{\{x_1\}}\cup\Delta_{\{y_1\}}$.

Since $x_1$ is universal in $G_1$, the facets of $\Ind(G_1)$ are $\{x_1\}$ and the facets of
$\Ind(G_1-x_1)$; similarly for $G_2$. Hence the facets of $\Delta$ are the sets $\{x_1\}\cup M_2$ and
$M_1\cup\{y_1\}$, with $M_i$ a facet of $\Ind(G_i)$. A face of $\Delta$ with three elements lies in
$\{x_1\}\cup M_2$ with $M_2\subseteq V(G_2)\setminus\{y_1\}$, or in $M_1\cup\{y_1\}$ with $M_1\subseteq V(G_1)\setminus\{x_1\}$.
So the $2$-faces of $\Delta$ split into two families with the disjoint vertex sets
$\{x_1\}\cup V(G_2-y_1)$ and $\{y_1\}\cup V(G_1-x_1)$. Both families are nonempty: since $G_2$ is not
complete, $G_2-y_1$ has two nonadjacent vertices $u,u'$, and $\{x_1,u,u'\}\in\Delta$; similarly for $G_1$.
Hence $\Delta^{[2]}$ is disconnected.

By Theorem~\ref{thm:criteria}, $\Delta$ is not sequentially Cohen--Macaulay. By Lemma~\ref{lem:JS},
neither $S/I(G)^t$ nor $S/I(G)^{(t)}$ is sequentially Cohen--Macaulay, a contradiction. Thus, $G$ is
$(P_3\sqcup P_3)$-free.
\end{proof}

\begin{lemma}\label{lem:P3K3}
Let $G$ be a simple graph. Assume that $S/I(G)^t$ is sequentially Cohen--Macaulay for some $t\ge3$.
Then $G$ is $(P_3\sqcup K_3)$-free.
\end{lemma}

\begin{proof}
By Corollary~\ref{cor:P4C4} and Lemma~\ref{lem:P3P3}, we deduce that $G$ is
$(P_4,C_4,P_3\sqcup P_3)$-free. Hence every connected component of $G$ with at least two vertices has a universal vertex. Fix $t\ge 3$, assume by contradiction that $G$ has an induced $P_3\sqcup K_3$, and choose such a
graph $G$ with the smallest number of vertices. Such a graph $G$ cannot be connected, as otherwise it
would contain a universal vertex $x$, and $G-x$ would still contain an induced $P_3\sqcup K_3$ and satisfy the hypothesis by Lemma~\ref{lem:univ}, contradicting the minimality of $|V(G)|$.

As in the proof of Lemma~\ref{lem:P3P3}, $G$ has at least two connected components, one containing an
induced $P_3$ and one containing an induced $K_3$, and applying Lemma~\ref{lem:local} we may assume that
$G=G_1\sqcup G_2$. If $G_2$ is noncomplete, it contains an induced $P_3$, and $G$ contains an induced
$P_3\sqcup P_3$, contradicting Lemma~\ref{lem:P3P3}. Thus we may assume that $G_2$ is complete with at least $3$ vertices.

Let $R=\kk[x_1,\dots,x_m]$ be the polynomial ring on the vertices of $G_1$, where $x_1$ corresponds to a
universal vertex of $G_1$, and set $\mathfrak p=(x_2,\dots,x_m)$. Similarly, let $S'=\kk[y_1,\dots,y_n]$ be the
polynomial ring on the vertices of $G_2$ and set $\mathfrak m_2=(y_1,\dots,y_n)$. Write
$T=\kk[x_1,\dots,x_m,y_1,\dots,y_n]$, $I_1=I(G_1)$, and $I_2=I(G_2)$. Set $f=x_1^{t-2}y_1y_2y_3$.

We compute $\Delta=\Delta(\sqrt{I(G)^t:f})$ by Lemma~\ref{lem:ord}. Let $\ba$ be the exponent vector of
$f$. An independent set of $G$ is $F=F_1\cup F_2$ with $F_1$ independent in $G_1$ and $|F_2|\le1$. The
vertices of positive weight are $x_1$ and $y_1,y_2,y_3$; the neighbors of $x_1$ have weight $0$, and
$x_1$ is not adjacent to any $y_i$. A maximum $\ba$-matching of the triangle $y_1y_2y_3$ with weights
$1,1,1$ has size $1$. Hence
\[
\kappa_\ba(F)=(t-2)\,[x_1\in N_G(F_1)]+\begin{cases}1,&F_2=\emptyset,\\ 2,&F_2=\{y_i\},\ i\le3,\\ 3,&F_2=\{y_j\},\ j\ge4.\end{cases}
\]
Since $x_1$ is universal in $G_1$, $x_1\in N_G(F_1)$ unless $F_1\subseteq\{x_1\}$. Therefore $\kappa_\ba(F)\le t-1$
if and only if either $F_2=\emptyset$; or $F_2=\{y_i\}$ with $i\le3$ and $F_1\subseteq\{x_1\}$; or
$F_2=\{y_j\}$ with $j\ge4$, $F_1\subseteq\{x_1\}$ and $t\ge4$. In particular $\emptyset\in\Delta$, i.e.\
$f\notin I(G)^t$, and
\[
\Delta=\Ind(G_1)\cup\big\{\{y\},\{x_1,y\}\ \big|\ y\in Y\big\},\qquad
Y=\begin{cases}\{y_1,y_2,y_3\}&t=3,\\ \{y_1,\dots,y_n\}&t\ge4.\end{cases}
\]
In terms of ideals this is the formula

\[
\sqrt{I(G)^t:f}=
\begin{cases}
I_1+(y_4,\dots,y_n)+I_2+\mathfrak p\mathfrak m_2&\text{if }t=3,\\
I_1+I_2+\mathfrak p\mathfrak m_2&\text{if }t\ge4.
\end{cases}
\]

Since $x_1$ is universal in $G_1$, $\Ind(G_1)=\Ind(G_1-x_1)\sqcup\{x_1\}$, and $\Ind(G_1-x_1)$ has an
edge because $G_1$ is not complete. The edges of $\Delta$ are the edges of $\Ind(G_1-x_1)$ and the edges
$\{x_1,y\}$, $y\in Y$; they have the disjoint vertex sets $V(G_1)\setminus\{x_1\}$ and $\{x_1\}\cup Y$. Consequently, $\Delta^{[1]}$ is disconnected. By Theorem~\ref{thm:criteria}, $\Delta$ is not sequentially
Cohen--Macaulay. By Lemma~\ref{lem:JS}, $S/I(G)^t$ is not sequentially Cohen--Macaulay, a contradiction.
Thus, $G$ is $(P_3\sqcup K_3)$-free.
\end{proof}

\section{Preservation of the sequential Cohen--Macaulay property of powers and symbolic powers}\label{sec:pres}

In this section, we establish the preservation of the sequential Cohen--Macaulay property of powers and
symbolic powers under join and disjoint union with complete graphs, and then complete the proofs of the
main theorems. For $\bb$ and $s\in\mathbb Z$ we use $\Gamma_{\bb,s}(H)$ as in Section~\ref{sec:obs}; it is
void if $s<0$. If it is not void, it is the Stanley--Reisner complex of $\sqrt{I(H)^{(s+1)}:x^\bb}$ by
Lemma~\ref{lem:sym}. Moreover $\Gamma_{\bb,s}(H)\subseteq\Gamma_{\bb,s'}(H)$ for $s\le s'$.

\begin{lemma}\label{lem:univsym}
Let $H$ be a simple graph and let $G=H\gj K_1$. Denote by $R$ and $S$ the polynomial rings on the
vertices of $H$ and $G$, respectively. Assume that $R/I(H)^{(s)}$ is sequentially Cohen--Macaulay for all
$1\le s\le t$. Then $S/I(G)^{(t)}$ is sequentially Cohen--Macaulay.
\end{lemma}

\begin{proof}
Assume that $S=\kk[x_1,\dots,x_n]$, where $x_1$ corresponds to the universal vertex, and that
$R=\kk[x_2,\dots,x_n]$ is viewed as a subring of $S$. Let $f=x_1^ag\in S$ with $g\in R$.
Assume that $f\notin I(G)^{(t)}$. Let $\bb$ be the exponent vector of $g$. The facets of $\Ind(G)$ are
$\{x_1\}$, of cost $\bb(V(H))$, and the facets $M'$ of $\Ind(H)$, of cost $a+\bb(V(H)\setminus M')$. By
Lemma~\ref{lem:sym},
\[
\Delta\big(\sqrt{I(G)^{(t)}:f}\big)=\Gamma_{\bb,t-1-a}(H)\quad\text{or}\quad\Gamma_{\bb,t-1-a}(H)\sqcup\{x_1\},
\]
the second case occurring if and only if $\bb(V(H))\le t-1$. If $\Gamma_{\bb,t-1-a}(H)$ is void (e.g.\ if
$a=t$), the complex is the point $\{x_1\}$, which is Cohen--Macaulay. Otherwise it is the complex of
$\sqrt{I(H)^{(t-a)}:g}$ with $1\le t-a\le t$, which is sequentially Cohen--Macaulay by hypothesis and
Lemma~\ref{lem:JS}; by Lemma~\ref{lem:point} so is its union with $\{x_1\}$. The conclusion follows from
Lemma~\ref{lem:JS}.
\end{proof}

\begin{lemma}\label{lem:nested}
Let $\Gamma_1\supseteq\Gamma_2\supseteq\cdots\supseteq\Gamma_n$ be a descending chain of non-void simplicial
complexes on a vertex set $V$. Let $y_1,\dots,y_n$ be distinct vertices not in $V$, and set
$\Gamma=\bigcup_{j=1}^n\Gamma_j*\{y_j\}$. Then we have:
\begin{enumerate}[label=(\arabic*)]
\item If each $\Gamma_j$ is vertex decomposable, then $\Gamma$ is vertex decomposable.
\item If each $\Gamma_j$ is sequentially Cohen--Macaulay, then $\Gamma$ is sequentially Cohen--Macaulay.
\end{enumerate}
\end{lemma}

\begin{proof}
(1) For $n=1$, $\Gamma=\Gamma_1*\{y_1\}$ is a cone, and this operation preserves vertex
decomposability. For $n\ge2$, consider the vertex $y_n$. We have
\[
\lk_\Gamma(y_n)=\Gamma_n\quad\text{and}\quad\del_\Gamma(y_n)=\bigcup_{j=1}^{n-1}\Gamma_j*\{y_j\}.
\]
Since $\Gamma_n\subseteq\Gamma_1$, every face $\tau$ of $\lk_\Gamma(y_n)$ satisfies $\tau\cup\{y_1\}\in\del_\Gamma(y_n)$, so
$\tau$ is not a facet of $\del_\Gamma(y_n)$; thus $y_n$ is a shedding vertex. By induction on $n$,
$\del_\Gamma(y_n)$ is vertex decomposable, and so is $\Gamma$.

(2) By Theorem~\ref{thm:criteria}(2) it suffices to show that $\Gamma^{[k]}$ is Cohen--Macaulay for every
$k\ge0$ for which it is not void. For $k=0$ this is clear. Let $k\ge1$. A $k$-face of $\Gamma$ either has
the form $\{y_i\}\cup\rho$ with $\rho$ a $(k-1)$-face of $\Gamma_i$, or contains no $y_i$, and then is a
$k$-face of some $\Gamma_i\subseteq\Gamma_1$. Hence
\[
\Gamma^{[k]}=Z\cup Y_1\cup\cdots\cup Y_n,\qquad Z=\Gamma_1^{[k]},\quad Y_i=\{y_i\}*\Gamma_i^{[k-1]}.
\]
If $\Gamma_1$ has no $(k-1)$-face, all pieces are void. Otherwise let $s$ be the largest index such that
$\Gamma_s$ has a $(k-1)$-face; by nestedness, $Y_i$ is void exactly for $i>s$. Every $(k-1)$-face of $\Gamma_i$
is a $(k-1)$-face of $\Gamma_1$, so $\Gamma_i^{[k-1]}\subseteq\Gamma_1^{[k-1]}$.

\emph{Step 1.} For $i\le s$, $\Gamma_i^{[k-1]}$ is Cohen--Macaulay of dimension $k-1$
(Theorem~\ref{thm:criteria}(2)), so the cone $Y_i$ is Cohen--Macaulay of dimension $k$. If $Z$ is not
void, it is Cohen--Macaulay of dimension $k$.

\emph{Step 2.} Put $W_1=Z\cup Y_1$ (or $W_1=Y_1$ if $Z$ is void). Since $y_1\notin V$,
$Z\cap Y_1=Z\cap\Gamma_1^{[k-1]}$. Every face of $Z$ of dimension $\le k-1$ lies in a $k$-face of $\Gamma_1$,
hence in a $(k-1)$-face of $\Gamma_1$, hence in $\Gamma_1^{[k-1]}$, while no $k$-face does. Thus
$Z\cap Y_1=Z^{(k-1)}$, which is Cohen--Macaulay of dimension $k-1$ by Lemma~\ref{lem:skeleton}. By
Lemma~\ref{lem:gluing}, $W_1$ is Cohen--Macaulay of dimension $k$.

\emph{Step 3.} For $2\le i\le s$ put $W_i=W_{i-1}\cup Y_i$. Since $y_i$ is not a vertex of $W_{i-1}$,
$Y_i\cap W_{i-1}=\Gamma_i^{[k-1]}\cap W_{i-1}=\Gamma_i^{[k-1]}$, because
$\Gamma_i^{[k-1]}\subseteq\Gamma_1^{[k-1]}\subseteq Y_1\subseteq W_{i-1}$. This is Cohen--Macaulay of dimension $k-1$, and
Lemma~\ref{lem:gluing} shows that $W_i$ is Cohen--Macaulay of dimension $k$. Finally $\Gamma^{[k]}=W_s$.
\end{proof}

\begin{lemma}\label{lem:cliquesym}
Let $H$ be a simple graph and let $G=H\sqcup K_n$, where $n\ge1$. Denote by $R$ and $S$ the polynomial
rings on the vertices of $H$ and $G$, respectively. Assume that $R/I(H)^{(s)}$ is sequentially
Cohen--Macaulay for all $1\le s\le t$. Then $S/I(G)^{(t)}$ is sequentially Cohen--Macaulay.
\end{lemma}

\begin{proof}
Let $V(K_n)=\{y_1,\dots,y_n\}$ and let $f=g\cdot y_1^{b_1}\cdots y_n^{b_n}$, where by symmetry we may
assume that $b_1\ge\cdots\ge b_n$ and $g\in R$, with exponent vector $\bb$. Set $B=\sum_{j=1}^nb_j$ and
$t_j=t-(B-b_j)$, so that $t_1\ge\cdots\ge t_n$. The facets of $\Ind(G)$ are the sets $M'\cup\{y_j\}$ with $M'$ a facet of $\Ind(H)$, and the cost of
$M'\cup\{y_j\}$ is $\bb(V(H)\setminus M')+(B-b_j)$. By Lemma~\ref{lem:sym}, for $f\notin I(G)^{(t)}$,
\[
\Delta\big(\sqrt{I(G)^{(t)}:f}\big)=\bigcup_{j=1}^n\Gamma_{\bb,t_j-1}(H)*\{y_j\},
\qquad \Gamma_{\bb,t_1-1}(H)\supseteq\cdots\supseteq\Gamma_{\bb,t_n-1}(H).
\]
Omit the void terms; by nestedness these are the last ones, and at least the first term is not void.
Each remaining $\Gamma_{\bb,t_j-1}(H)$ is the complex of $\sqrt{I(H)^{(t_j)}:g}$ with $1\le t_j\le t$, hence
sequentially Cohen--Macaulay by hypothesis and Lemma~\ref{lem:JS}. So,
\[
\sqrt{I(G)^{(t)}:f}=\bigcap_{j=1}^n\Big(L_j+(y_1,\dots,\widehat{y_j},\dots,y_n)\Big).
\]
The conclusion follows from Lemma~\ref{lem:nested} and Lemma~\ref{lem:JS}.
\end{proof}

\begin{proof}[Proof of Theorem~\ref{thm:sym}]
The implication (1)$\Rightarrow$(2) is immediate. The implication (2)$\Rightarrow$(3) follows from
Corollary~\ref{cor:P4C4} (that is, Lemmas~\ref{lem:C4}, \ref{lem:P4} and~\ref{lem:P4t3}) and
Lemma~\ref{lem:P3P3}. Finally, (3)$\Rightarrow$(1) follows from Proposition~\ref{prop:classT},
Lemma~\ref{lem:univsym}, and Lemma~\ref{lem:cliquesym}, by induction on $|V(G)|$, proving the
statement for all $t$ simultaneously; the starting graphs $K_n$ are covered by
Lemma~\ref{lem:cliquesym} with $H$ empty.
\end{proof}

We now turn to ordinary powers. First, we have the following:

\begin{lemma}\label{lem:budget}
Let $B_1,\dots,B_n$ be pairwise disjoint sets of vertices, and set $V=B_1\cup\cdots\cup B_n$. Let
$c:V\to\NN$ be a function and let $t$ be an integer. Set
\[
\Delta=\Big\{F\subseteq V\ \Big|\ |F\cap B_j|\le1\text{ for all }j\text{ and }\sum_{v\in F}c(v)\le t\Big\}.
\]
Then $\Delta$ is vertex decomposable (if $t\ge0$; for $t<0$ it is void).
\end{lemma}

\begin{proof} We argue by induction on $|V|$. Elements $v$ with $c(v)>t$ are not vertices of $\Delta$, and we may
remove them. So we may assume that $c(v)\le t$ for all $v\in V$. If $\Delta$ is a
simplex, the conclusion is clear. Thus assume that $\Delta$ is not a simplex.

If $|B_r|\ge2$ for some $r$, let $v$ be an element of $B_r$ with maximal $c$-value, namely
$c(v)=\max\{c(u)\mid u\in B_r\}$. We have
\[
\del_\Delta(v)=\Big\{F\subseteq V\setminus\{v\}\ \Big|\ |F\cap(B_j\setminus\{v\})|\le1\text{ for all }j\text{ and }\sum_{u\in F}c(u)\le t\Big\}
\]
and
\[
\lk_\Delta(v)=\Big\{F\subseteq V\setminus B_r\ \Big|\ |F\cap B_j|\le1\text{ for all $j\ne r$}\text{ and }\sum_{u\in F}c(u)\le t-c(v)\Big\}.
\]
Now let $F$ be a facet of $\del_\Delta(v)$. Assume by contradiction that $F\cup\{v\}$ is a face of $\Delta$.
Then $F\cap B_r=\emptyset$. Since $|B_r|\ge2$, there exists an element $w\in B_r\setminus\{v\}$. Then $F\cup\{w\}$ is
a face of $\del_\Delta(v)$ because
\[
\sum_{u\in F}c(u)+c(w)\le\sum_{u\in F}c(u)+c(v)\le t,
\]
which contradicts that $F$ is a facet of $\del_\Delta(v)$. By induction, $\del_\Delta(v)$ and $\lk_\Delta(v)$ are
both vertex decomposable, and $v$ is a shedding vertex.

Now assume that $|B_r|=1$ for all $r$, i.e., $|B_1|=\cdots=|B_n|=1$. Let $v$ be an element of $V$ with
maximal $c$-value, and assume that $v\in B_j$. By induction, $\del_\Delta(v)$ and $\lk_\Delta(v)$ are both
vertex decomposable. Let $F$ be a facet of $\del_\Delta(v)$, and assume by contradiction that
$F\cup\{v\}\in\Delta$. Since $\Delta$ is not a simplex, $F\cup\{v\}\ne V$, so there exists
$w\in V\setminus(F\cup\{v\})$. Then $F\cup\{w\}$ is a face of $\del_\Delta(v)$, since
$\sum_{u\in F}c(u)+c(w)\le\sum_{u\in F}c(u)+c(v)\le t$ by the choice of $v$, which is a contradiction. Thus $v$
is also a shedding vertex, and the conclusion follows.
\end{proof}

We denote by $\Delta^t_\ba(G)$ the Stanley--Reisner complex of $\sqrt{I(G)^t:x^\ba}$, as in Lemma~\ref{lem:ord}, which
gives the description used below. We set $\Delta^s_\ba(G)$ to be void for
$s\le0$.

\begin{lemma}\label{lem:cliques}
Let $G=K_{r_1}\sqcup\cdots\sqcup K_{r_m}$ be the disjoint union of $m$ cliques. Then $S/I(G)^t$ is sequentially
Cohen--Macaulay for all $t\ge1$.
\end{lemma}

\begin{proof}
Let $B_1,\dots,B_m$ be the vertex sets of $K_{r_1},\dots,K_{r_m}$, respectively. We have
$V=B_1\sqcup\cdots\sqcup B_m$. Let $\ba$ be an exponent vector with $x^\ba\notin I(G)^t$. For each
$i=1,\dots,m$, set $p_i=\ord_I(x^{\ba|_{B_i}})$, the order of the restriction to $B_i$; this is known by
\cite[Lemma 2.20]{MV1}, though we do not need an explicit formula here. Let $F$ be an independent set of
$G$, equivalently $|F\cap B_i|\le1$ for all $i$. Let $U$ be the set of indices $j$ such that $|F\cap B_j|=1$.
By Lemma~\ref{lem:ord}, since $N_G(F)=\bigcup_{j\in U}(B_j\setminus F)$ and $V\setminus N_G[F]=\bigcup_{j\notin U}B_j$, $F$ is a face of $\Delta^t_\ba(G)$ if and only if
\begin{equation}\label{eq:cl}
\sum_{j\in U}|\ba|_{B_j}|-\sum_{v\in F}a_v+\sum_{j\notin U}p_j\le t-1.
\end{equation}
For an element $v\in V$, we define a function $c:V\to\NN$ as follows: let $\ell$ be the index such that
$v\in B_\ell$, and set
\[
c(v)=\sum_{u\in B_\ell\setminus\{v\}}a_u-p_\ell.
\]
Here $c(v)\ge0$, because every edge of $K_{r_\ell}$ has an endpoint other than $v$, so
$p_\ell\le\sum_{u\in B_\ell\setminus\{v\}}a_u$. Then \eqref{eq:cl} is equivalent to
\[
\sum_{v\in F}c(v)\le t-1-\sum_{i=1}^mp_i.
\]
By Lemma~\ref{lem:budget}, $\Delta^t_\ba(G)$ is vertex decomposable, hence sequentially Cohen--Macaulay
by Theorem~\ref{thm:criteria}(5). By Lemma~\ref{lem:JS}, $S/I(G)^t$ is sequentially Cohen--Macaulay.
\end{proof}

\begin{lemma}\label{lem:ordops}
Let $H$ be a finite simple graph and let $t\ge1$.
\begin{enumerate}[label=(\arabic*)]
\item If $R/I(H)^t$ is sequentially Cohen--Macaulay, then $S/I(H\sqcup K_1)^t$ is sequentially
Cohen--Macaulay.
\item If $R/I(H)^s$ is sequentially Cohen--Macaulay for all $1\le s\le t$, then $S/I(H\gj K_1)^t$ is
sequentially Cohen--Macaulay.
\item If $R/I(H)^s$ is sequentially Cohen--Macaulay for all $1\le s\le t$, then $S/I(H\sqcup K_2)^t$ is
sequentially Cohen--Macaulay.
\end{enumerate}
Here, in each statement, $R$ denotes the polynomial ring on the vertices of $H$ and $S$ denotes the
polynomial ring on the vertices of the graph resulting from the corresponding operation on $H$.
\end{lemma}

\begin{proof}
Part (1) is immediate by Lemma~\ref{lem:tensor}).

For (2), let $G=H\gj K_1$, so that $\Ind(G)=\Ind(H)\sqcup\{\{x_1\}\}$, where $x_1$ corresponds to the vertex of
$K_1$. Let $x^\ba=x_1^{a_1}x^\bb$, where $\bb$ is the restriction of $\ba$ to $V(H)$. By Lemma~\ref{lem:ord},
a nonempty face $F$ of $\Ind(H)$ is a face of $\Delta^t_\ba(G)$ if and only if it is a face of
$\Delta^{t-a_1}_\bb(H)$ (indeed $x_1\in N_G(F)$ and $V(G)\setminus N_G[F]=V(H)\setminus N_H[F]$, so
$\kappa_\ba(F)=a_1+\kappa_\bb(F)$). Hence $\Delta^t_\ba(G)$ is one of $\{\emptyset\}$, $\{\emptyset,\{x_1\}\}$, $\Delta^{t-a_1}_\bb(H)$, or the union of
$\Delta^{t-a_1}_\bb(H)$ with a single vertex $\{x_1\}$. In either case, the sequential Cohen--Macaulay
property of $\Delta^{t-a_1}_\bb(H)$ implies that
of $\Delta^t_\ba(G)$ by Lemma~\ref{lem:point} for the last case. The conclusion follows from Lemma~\ref{lem:JS}.

For (3), let $G=H\sqcup K_2$ with new edge $\{x,y\}$, and let $x^\ba=x^{a_x}y^{a_y}x^\bb$ with $\bb=\ba|_{V(H)}$;
by symmetry $a_x\ge a_y$. An independent set of $G$ is $F'\cup F''$ with $F'\in\Ind(H)$ and
$F''\in\{\emptyset,\{x\},\{y\}\}$. Both $N_G(\cdot)$ and $\nu_\ba$ are additive over the two components, so
$\kappa_\ba(F'\cup F'')=\kappa_\bb(F')+\kappa(F'')$, where $\kappa(\emptyset)=\nu_\ba(K_2)=\min(a_x,a_y)=a_y$,
$\kappa(\{x\})=a_y$ and $\kappa(\{y\})=a_x$. By Lemma~\ref{lem:ord},
\[
\Delta^t_\ba(G)=\{x\}*\Delta^{t-a_y}_\bb(H)\ \cup\ \{y\}*\Delta^{t-a_x}_\bb(H),
\qquad\Delta^{t-a_x}_\bb(H)\subseteq\Delta^{t-a_y}_\bb(H),
\]
where the faces with $F''=\emptyset$ lie in the first cone. If $\Delta^{t-a_x}_\bb(H)$ is void, this is a cone
over $\Delta^{t-a_y}_\bb(H)$. In all cases the non-void complexes involved are $\Delta^s_\bb(H)$ with
$1\le s\le t$, which are sequentially Cohen--Macaulay by hypothesis and Lemma~\ref{lem:JS}.
Lemma~\ref{lem:nested}(2) (with $n\le2$) shows that $\Delta^t_\ba(G)$ is sequentially Cohen--Macaulay, and
Lemma~\ref{lem:JS} concludes.
\end{proof}

\begin{proof}[Proof of Theorem~\ref{thm:pow}]
The implication (1)$\Rightarrow$(2) is immediate. The implication (2)$\Rightarrow$(3) follows from Corollary~\ref{cor:P4C4} and Lemmas~\ref{lem:P3P3} and~\ref{lem:P3K3}. Finally, (3)$\Rightarrow$(1)
follows from Proposition~\ref{prop:classU}, Lemma~\ref{lem:cliques}, and Lemma~\ref{lem:ordops}, by
induction on $|V(G)|$, proving the statement for all $t$ simultaneously.
\end{proof}

\begin{example}\label{ex:P5}
Let $G=P_5$ with path $v_1v_2v_3v_4v_5$. Then $S/I(G)^2=S/I(G)^{(2)}$ is sequentially Cohen--Macaulay,
although $G$ contains an induced $P_4$. Indeed, $G$ is bipartite, so $I(G)^{(2)}=I(G)^2$ \cite{SVV}. The
facets of $\Ind(G)$ are $T=\{v_1,v_3,v_5\}$, $e_1=\{v_1,v_4\}$, $e_2=\{v_2,v_4\}$ and $e_3=\{v_2,v_5\}$, with
costs
\[
c(T)=a_2+a_4,\quad c(e_1)=a_2+a_3+a_5,\quad c(e_2)=a_1+a_3+a_5,\quad c(e_3)=a_1+a_3+a_4 .
\]
A complex $\Gamma=\Gamma_{\ba,1}(G)$ has dimension at most $2$, at most one $2$-face, and all its facets have at
least two vertices. By Theorem~\ref{thm:criteria}, $\Gamma$ is sequentially Cohen--Macaulay if and only if it
is connected. The facets meet as the $4$-cycle $T-e_1-e_2-e_3-T$, with $T\cap e_2=e_1\cap e_3=\emptyset$. So $\Gamma$
can only be disconnected if it contains an opposite pair but neither of the other two facets.

If $e_1,e_3$ are selected, then $c(T)+c(e_2)\le c(e_1)+c(e_3)\le2$, so $T$ or $e_2$ is selected. If $T,e_2$
are selected, then $a_2+a_4\le1$ and $a_1+a_3+a_5\le1$. If $a_3=1$, then $a_1=a_5=0$ and
$c(e_1)=1+a_2$, $c(e_3)=1+a_4$, one of which is $1$. If $a_3=0$, then $c(e_1)+c(e_3)\le2$. In all cases
$\Gamma$ is connected. Lemmas~\ref{lem:sym} and~\ref{lem:JS} give our statement.
\end{example}

Finally, we end this article with a following remark. These computations are inspired by the computer algebra systems such as Macaulay2 \cite{GS}. 

\begin{remark}
Let $G=P_3\sqcup K_3$. Then, $S/I(G)^{(t)}$ is sequentially
Cohen--Macaulay for all $t$, while $S/I(G)^t$ is sequentially Cohen--Macaulay for $t\le2$ and
not for $t\ge3$. For $t=2$ the class of graphs with $S/I(G)^{(2)}$ sequentially Cohen--Macaulay is
strictly larger than in Theorem~\ref{thm:sym}; it contains $P_5$ and $C_5$. It is not closed under
induced subgraphs, since $P_4$ does not belong to it: for the path $1-2-3-4$ and $\ba=(0,1,1,0)$, the
complex $\Gamma_{\ba,1}(P_4)=\langle\{1,3\},\{2,4\}\rangle$ consists of two disjoint edges. It would be
interesting to describe this class.
\end{remark}

\subsection*{Acknowledgments}
The authors acknowledge the use of Claude (Anthropic, model Claude Opus 5.5) during the preparation of this work. The AI system was used to explore proof strategies, draft parts of the arguments to carry out the computer experiments reported in the remarks, and to help prepare the manuscript. Every proof in this paper has been checked by the authors, who take full responsibility for its correctness and for the final text.

\end{document}